\documentclass{iaims}
\iaimsmeta{number=2026.0048, version=1, posted={2 December 2026}, report=sh-165, doi=10.5281/zenodo.24734178}

\usepackage{mathtools}
\usepackage{tabularx}
\usepackage{enumitem}
\usepackage[capitalise,nameinlink]{cleveref}

\newcommand{\Q}{\mathbb Q}
\newcommand{\Z}{\mathbb Z}
\newcommand{\R}{\mathbb R}
\newcommand{\F}{\mathbb F}
\newcommand{\A}{\mathbb A}
\newcommand{\St}{\mathrm{St}}
\newcommand{\Gal}{\mathrm{Gal}}
\newcommand{\Frob}{\mathrm{Frob}}
\newcommand{\GL}{\mathrm{GL}}
\newcommand{\SL}{\mathrm{SL}}
\newcommand{\GU}{\mathrm{GU}}
\newcommand{\SU}{\mathrm{SU}}
\newcommand{\PGU}{\mathrm{PGU}}
\newcommand{\PSU}{\mathrm{PSU}}
\newcommand{\PGL}{\mathrm{PGL}}
\newcommand{\SO}{\mathrm{SO}}
\newcommand{\diag}{\mathrm{diag}}
\newcommand{\adj}{\mathrm{adj}}
\newcommand{\Fq}{\F_{q^2}}
\newcommand{\Dsym}{\mathcal D}
\newcommand{\TT}{\mathbb T}

\begin{document}

\title{Galois realizations of \(U_3(8)\) and \(U_3(9)\) over \(\mathbb{Q}\)}

\author{T. Shaska}
\address{Institute for Artificial Intelligence and Mathematical Sciences, Auburn Hills, MI, USA}
\email{shaska@i-aims.com}

\date{\today}


\begin{abstract}
We prove that the simple groups $U_3(8)$ and $U_3(9)$ are Galois groups over $\Q$. The method is that of the author's realization of $L_3(8)$, with a character of the level in place of a weight. The extensions are cut out by three-dimensional mod $p$ representations which, by Scholze's theorem, are attached to Hecke eigenclasses in the top homology of $\Gamma_0(N)\subset\SL_3(\Z)$ with coefficients twisted by a character $\varepsilon$ of $(\Z/N)^\times$, at $N=223$ for $p=2$ and at $N=181$ and $N=281$ for $p=3$. Transpose-inverse composed with the Frobenius of the coefficient field acts as an involution on the systems of Hecke eigenvalues with values in that field. One computed relation and the simplicity of one eigenvalue make a system fixed by this involution, and its representation then preserves a Hermitian form. Frobenius elements of orders $19$ and $7$, respectively $73$ and $80$, force the projective image to be the whole group. We obtain a $U_3(8)$-extension of $\Q$ unramified outside $\{2,223\}$ and three linearly disjoint $U_3(9)$-extensions, two unramified outside $\{3,181\}$ and one outside $\{3,281\}$. The four eigenclasses are torsion classes, which are not reductions of characteristic zero classes of the same level and weight. The Hecke computations were carried out in exact arithmetic by three independent implementations.
\end{abstract}

\maketitle

\section{Introduction}

The inverse Galois problem asks whether every finite group is the Galois group of a Galois extension of $\Q$. Among the nonabelian simple groups of order at most $10^8$ only a few were, until recently, not known to be Galois groups over $\Q$. The Mathieu group $M_{23}$ was realized by Huang, Jackson, Lee, Poonen, Pries and Zhang \cite{M23}, and the Suzuki group $\mathrm{Sz}(8)$ by Biallas \cite{Biallas}. In \cite{ShaskaU34} the author showed that the unitary group $U_3(4)$ is the Galois group of a regular extension of $\Q(t)$, using a rational point on a reduced Hurwitz curve of genus three. In \cite{ShaskaL38} the linear group $L_3(8)$ was realized by three Galois extensions of $\Q$, cut out by mod $2$ Galois representations attached to Hecke eigenclasses in the Steinberg homology of congruence subgroups of $\SL_3(\Z)$. Among the unitary groups $U_3(q)=\PSU_3(\F_q)$, Reiter \cite{Reiter} realized $U_3(3)$ and $U_3(7)$, and Dieulefait, Florit and Vila \cite{DFV} realized $U_3(5)$. This paper treats the next two cases after $U_3(4)$, the groups $U_3(8)$ and $U_3(9)$, of orders $5\,515\,776$ and $42\,573\,600$.

The rigidity method and its variants produce regular realizations over $\Q(t)$ from rational points on Hurwitz spaces \cite{MM}, and this is how $U_3(4)$ was realized in \cite{ShaskaU34}. For $U_3(8)$ and $U_3(9)$ the Hurwitz spaces have not produced realizations so far, and for two ramification types of $U_3(9)$ and one of $U_3(8)$ the equations of the Hurwitz curves rule out regular realizations over $\Q(t)$ \cite{Shaska162}. We use instead the method of \cite{ShaskaL38}. The group $U_3(q)$ is the image of the special unitary group $\SU_3(q)\subset\GL_3(\F_{q^2})$ in $\PGL_3(\F_{q^2})$. It therefore suffices to find a continuous representation $\rho\colon\Gal(\overline\Q/\Q)\to\GL_3(\overline\F_p)$ whose projective image is $U_3(q)$. In \cite{ShaskaL38} the image $\SL_3(\F_8)$ was obtained from classes of level $\Gamma_0(q)$ with trivial character and coefficients in a module of $\GL_3(\F_2)$. Here a unitary image is obtained from a character of the level.

Representations of this kind are predicted by Ash's conjecture \cite{Ash92} for Hecke eigenclasses in the mod $p$ cohomology of congruence subgroups of $\SL_3(\Z)$, and Scholze proved that such eigenclasses have attached Galois representations \cite{Scholze}. Computations of Hecke eigenvalues for congruence subgroups of $\SL_3(\Z)$ go back to Ash, Grayson and Green \cite{AGG}, and Ash, Doud and Pollack found many three-dimensional mod $p$ representations matching eigenclasses \cite{ADP}. A unitary image of this kind was met by Mascot \cite{Mascot}. From the mod $3$ representation attached to the non-self-dual form of level $128$ of van Geemen and Top \cite{GT}, which has values in $\GL_3(\F_9)$, he computed a polynomial of degree $28$, ramified only at $2$ and $3$, whose Galois group is $U_3(3)$. That representation occurs in the \'etale cohomology of a surface. We do not know such a geometric source for the representations used here.

As in \cite{ShaskaL38}, we compute the top homology of $\Gamma_0(N)\subset\SL_3(\Z)$, for a prime $N$, now with coefficients twisted by a character $\varepsilon$ of $(\Z/N)^\times$ with values in a finite field of characteristic $p$. Bykovskii's presentation of the Steinberg module \cite{Byk,CP} turns this homology into a finite-dimensional vector space $X_\varepsilon$ with explicit generators and relations. The Hecke operators are computed on it with Hermite representatives of the double cosets and the reduction algorithm of Ash and Rudolph \cite{AR}. Transpose-inverse induces a duality between $X_\varepsilon$ and $X_{\varepsilon^{-1}}$. When the coefficient field is $\F_{q^2}$ and $\varepsilon^q=\varepsilon^{-1}$, this duality composed with the $q$-th power Frobenius is an involution on the systems of Hecke eigenvalues of $X_\varepsilon$ with values in $\F_{q^2}$. The representation attached to a fixed system preserves a Hermitian form. A single relation between the eigenvalues at one prime, together with the simplicity of one eigenvalue, forces a system to be fixed. The unitary group thus enters through the coefficients. The representation can be realized over the field generated by its Hecke eigenvalues.

A search over prime levels $N\le401$ finds such systems at $N=223$ for $p=2$ and $\varepsilon$ of order $3$, and at $N=181$, where there are two of them, and $N=281$ for $p=3$ and $\varepsilon$ of order $10$. Frobenius elements of orders $19$ and $7$, respectively $73$ and $80$, then force the projective image to be the whole group $U_3(8)$, respectively $U_3(9)$. For $p=2$ the determinant of the representation has order $3$, and this places the image in $U_3(8)$ and not merely in $\PGU_3(8)$. The result is a Galois extension of $\Q$ with group $U_3(8)$, unramified outside $\{2,223\}$, and three distinct Galois extensions with group $U_3(9)$, two unramified outside $\{3,181\}$ and one unramified outside $\{3,281\}$. Since the groups are simple, the four fields are linearly disjoint, so that $U_3(8)\times U_3(9)^3$ is a Galois group over $\Q$ as well. The level $223$ also carries one of the three $L_3(8)$-extensions of \cite{ShaskaL38}, which comes from the trivial character and the weight $\F_2^3$. That extension and the $U_3(8)$-extension found here are both unramified outside $\{2,223\}$, and they are linearly disjoint. Each extension is the splitting field of an irreducible polynomial of degree $q^3+1$, from the action of $U_3(q)$ on the isotropic points of the Hermitian plane. We have not computed these polynomials.

The existence of the representations rests on Scholze's theorem. For a totally real base field, \cite[Theorem~1.0.3]{Scholze} assumes Arthur's endoscopic classification of the automorphic representations of quasi-split symplectic groups \cite{Arthur}. Arthur's work relies on the stabilization of the twisted trace formula, proved by M\oe glin and Waldspurger \cite{MW} under the twisted weighted fundamental lemma, and on several results announced in \cite{Arthur}. The announced results were established by Atobe, Gan, Ichino, Kaletha, M\'inguez and Shin \cite{AGIKMS}, who isolate the twisted weighted fundamental lemma as the remaining input. Halleck-Dub\'e \cite{HalleckDube} proves the weighted fundamental lemma for Lie algebras of unramified quasi-split groups and its nonstandard variant. By Waldspurger's reduction these give the twisted weighted fundamental lemma in all sufficiently large residue characteristics, which suffices for the stabilization, and Halleck-Dub\'e concludes that the endoscopic classification for quasi-split classical groups is unconditional. Thus Scholze's theorem holds for $\GL_3$ over $\Q$, as in \cite{ShaskaL38}. The papers \cite{AGIKMS} and \cite{HalleckDube} are recent preprints, and our results depend on them only through Scholze's theorem.

The characteristic zero theory does not reach our classes. For each of the four systems the localization of the integral Hecke module is killed by $p$, so the system is not the reduction of a characteristic zero system of the same level, character and weight. The representations that Harris, Lan, Taylor and Thorne \cite{HLTT} attach to cuspidal automorphic representations of this level, character and weight therefore do not account for them.

The computations are finite and exact. The Hecke computations were carried out three times, with three implementations written independently of each other. The implementations agree on the dimensions of the spaces $X_\varepsilon$, on the simple eigenvalues and on all Hecke eigenvalues at the primes below $100$. The programs, their output and the group-theoretic data are in the supplementary files.

\section{The groups \texorpdfstring{$U_3(8)$}{U3(8)} and \texorpdfstring{$U_3(9)$}{U3(9)}}

Let $q$ be a power of a prime $p$ and write $\bar x=x^q$ for the involution of $\Fq$. Let $J$ be the antidiagonal matrix with entries $1$. The unitary group $\GU_3(q)$ is the group of $g\in\GL_3(\Fq)$ with $\bar g^{T}Jg=J$, and $\SU_3(q)=\GU_3(q)\cap\SL_3(\Fq)$. The center $Z$ of $\GU_3(q)$ consists of the scalars $\lambda$ with $\lambda^{q+1}=1$. Put $\PGU_3(q)=\GU_3(q)/Z$ and $U_3(q)=\PSU_3(q)=\SU_3(q)/(\SU_3(q)\cap Z)$, which is simple for $q>2$. Every nondegenerate Hermitian form on $\Fq^3$ is equivalent to the form with matrix $J$, so a group preserving such a form is conjugate to a subgroup of $\GU_3(q)$.

\begin{lemma}\label[lemma]{lem:psu}
\textup{(i)} $\PGU_3(9)=U_3(9)$.
\textup{(ii)} The image in $\PGU_3(8)$ of $g\in\GU_3(8)$ lies in $U_3(8)$ if and only if $\det g\in\mu_3$.
\end{lemma}

\begin{proof}
The determinant maps $\GU_3(q)$ onto the group $\mu_{q+1}$ of elements of norm one, since $\diag(\lambda,1,\bar\lambda^{-1})$ is unitary with determinant $\lambda^{1-q}$. Its kernel is $\SU_3(q)$, and $\det(Z)=\mu_{q+1}^3$. Hence the image of $g$ lies in $Z\SU_3(q)/Z=U_3(q)$ exactly when $\det g\in\mu_{q+1}^3$, and $\PGU_3(q)/U_3(q)$ is cyclic of order $\gcd(3,q+1)$. For $q=9$ this order is $1$. For $q=8$ the group $\mu_9$ is cyclic of order $9$ and $\mu_9^3=\mu_3$.
\end{proof}

The maximal subgroups of $U_3(8)$ and $U_3(9)$ are listed in the ATLAS \cite{ATLAS} and in \cite{BHR}. We have checked the orders below against the character table library \cite{CTblLib} of GAP \cite{GAP}.

\begin{lemma}\label[lemma]{lem:maxes}
\textup{(i)} The group $U_3(8)$ has order $2^9\cdot3^4\cdot7\cdot19$, and its element orders are $1,2,3,4,6,7,9,19,21$. Its maximal subgroups have orders $10752$, $1512$, $216$, $162$ and $57$. There are three classes of order $216$, and one class of each other order. The subgroup of order $57$ is $19{:}3$.
\textup{(ii)} The group $U_3(9)$ has order $2^5\cdot3^6\cdot5^2\cdot73$, and its element orders are $1,2,3,4,5,6,8,10,15,16,20,30,40,73,80$. Its maximal subgroups have orders $58320$, $7200$, $720$, $600$ and $219$, one class of each. The subgroup of order $219$ is $73{:}3$.
\end{lemma}

\begin{corollary}\label[corollary]{cor:generation}
A subgroup of $U_3(8)$ containing elements of orders $19$ and $7$ is the whole group. A subgroup of $U_3(9)$ containing elements of orders $73$ and $80$ is the whole group.
\end{corollary}

\begin{proof}
A proper subgroup lies in a maximal subgroup. In $U_3(8)$ only $19{:}3$ has order divisible by $19$, and it has no element of order $7$. In $U_3(9)$ only $73{:}3$ has order divisible by $73$, and it has no element of order $80$.
\end{proof}

\begin{lemma}\label[lemma]{lem:companion}
Let $k$ be a field and let $g\in\GL_3(k)$ have characteristic polynomial $P$ with three distinct roots in an algebraic closure of $k$. Then $g$ is conjugate in $\GL_3(k)$ to the companion matrix of $P$, and the two have the same order in $\PGL_3(k)$.
\end{lemma}

\begin{proof}
The minimal polynomial of $g$ equals $P$, so $k^3$ is a cyclic $k[g]$-module, and in a cyclic basis $g$ is the companion matrix.
\end{proof}

\section{The Hecke module}

\subsection{The Steinberg module}
Let $\St$ be the Steinberg module of $\Q^3$, the reduced homology in degree one of the Tits building of $\Q^3$, with its action of $\GL_3(\Q)$. Ash and Rudolph \cite{AR} attach to nonzero vectors $v_1,v_2,v_3\in\Q^3$ a modular symbol $[v_1,v_2,v_3]\in\St$ with the following properties.
\begin{enumerate}[label=(MS\arabic*)]
\item $[v_1,v_2,v_3]=0$ if $v_1,v_2,v_3$ are linearly dependent.
\item $[a_1v_1,a_2v_2,a_3v_3]=[v_1,v_2,v_3]$ for $a_i\in\Q^\times$.
\item $[v_{\pi(1)},v_{\pi(2)},v_{\pi(3)}]=\mathrm{sgn}(\pi)[v_1,v_2,v_3]$ for every permutation $\pi$.
\item $[v_1,v_2,v_3]=[w,v_2,v_3]+[v_1,w,v_3]+[v_1,v_2,w]$ for every nonzero $w\in\Q^3$.
\item $g[v_1,v_2,v_3]=[gv_1,gv_2,gv_3]$ for $g\in\GL_3(\Q)$.
\end{enumerate}
For a matrix $A$ with nonzero columns $v_1,v_2,v_3$ we write $[A]=[v_1,v_2,v_3]$, so that $g[A]=[gA]$. The symbols $[A]$ with $A\in\GL_3(\Z)$ are called unimodular. By Bykovskii's theorem \cite{Byk}, in the form of \cite[Theorem~B]{CP}, $\St$ is the abelian group generated by the unimodular symbols subject only to the relations
\begin{enumerate}[label=(B\arabic*)]
\item $[A\pi]=\mathrm{sgn}(\pi)[A]$ for every permutation matrix $\pi$,
\item $[A\,\diag(-1,1,1)]=[A]$,
\item $[v_1,v_2,v_3]=[v_1+v_2,v_2,v_3]+[v_1,v_1+v_2,v_3]$ whenever $(v_1,v_2,v_3)$ is a basis of $\Z^3$.
\end{enumerate}

\subsection{Coefficients and coinvariants}
Let $N$ be a prime and $\Gamma=\Gamma_0(N)$ the group of $\gamma\in\SL_3(\Z)$ whose bottom row is congruent to $(0,0,\ast)$ modulo $N$. Let $S$ be the semigroup of integral matrices with determinant prime to $N$ and bottom row congruent to $(0,0,\ast)$ modulo $N$. Since $(st)_{33}\equiv s_{33}t_{33}$ modulo $N$ for $s,t\in S$, the map $s\mapsto s_{33}$ modulo $N$ is a homomorphism $S\to(\Z/N)^\times$.

Let $\F$ be a finite field of characteristic $p\ne N$ and let $\varepsilon\colon(\Z/N)^\times\to\F^\times$ be a character with $\varepsilon(-1)=1$. Write $\varepsilon(s)=\varepsilon(s_{33})$ for $s\in S$, and let $\F_\varepsilon$ be the field $\F$ on which $s$ acts by $\varepsilon(s)$. The group $\Gamma$ acts diagonally on $\St\otimes\F_\varepsilon$, and we put
\[
X_\varepsilon=H_0(\Gamma,\St\otimes\F_\varepsilon)=(\St\otimes\F_\varepsilon)_\Gamma .
\]
In the coinvariants $[\gamma A]\otimes1=\varepsilon(\gamma)^{-1}[A]\otimes1$ for $\gamma\in\Gamma$.

\begin{lemma}\label[lemma]{lem:presentation}
For $A\in\GL_3(\Z)$ the class of $[A]\otimes1$ in $X_\varepsilon$ depends only on the bottom row $b$ of $A$ modulo $N$. Denote it by $e(b)$. Then $X_\varepsilon$ is the $\F$-vector space generated by the $e(b)$, $b\in\F_N^3\smallsetminus\{0\}$, subject to the relations
\begin{enumerate}[label=(R\arabic*)]
\item $e(\lambda b)=\varepsilon(\lambda)^{-1}e(b)$ for $\lambda\in\F_N^\times$,
\item $e(b_{\pi(1)},b_{\pi(2)},b_{\pi(3)})=\mathrm{sgn}(\pi)\,e(b_1,b_2,b_3)$ for every permutation $\pi$,
\item $e(-b_1,b_2,b_3)=e(b_1,b_2,b_3)$,
\item $e(b_1,b_2,b_3)=e(b_1+b_2,b_2,b_3)+e(b_1,b_1+b_2,b_3)$.
\end{enumerate}
\end{lemma}

\begin{proof}
If $A,A'\in\GL_3(\Z)$ have the same determinant and the same bottom row modulo $N$, then $\gamma=A'A^{-1}$ lies in $\SL_3(\Z)$ and has bottom row congruent to $(0,0,1)$, so $\gamma\in\Gamma$, $\varepsilon(\gamma)=1$ and $[A']\otimes1=[A]\otimes1$. Let $A$ have bottom row $b$, and put $\gamma_1=\diag(1,-1,-1)\in\Gamma$. The matrix $A''=\gamma_1A\,\diag(-1,-1,-1)$ has bottom row $b$ and determinant $-\det A$, and by (MS2) and $\varepsilon(-1)=1$ we have $[A'']\otimes1=[\gamma_1A]\otimes1=[A]\otimes1$. Hence the class depends only on $b$ modulo $N$.

The group $\GL_3(\Z)$ is a free $\Gamma$-set under left multiplication, and taking coinvariants is right exact. Therefore $X_\varepsilon$ is generated by the classes $[A]\otimes1$, $A\in\GL_3(\Z)$, subject to $[\gamma A]\otimes1=\varepsilon(\gamma)^{-1}[A]\otimes1$ for $\gamma\in\Gamma$ and to the images of (B1)--(B3). For $\lambda\in(\Z/N)^\times$ there is $\gamma\in\Gamma$ with $\gamma_{33}\equiv\lambda$, and $\gamma A$ has bottom row $\lambda b$. This gives (R1), and (B1)--(B3) become (R2)--(R4).
\end{proof}

The relations (R1)--(R3) say that $e(gb)=\chi(g)e(b)$ for $g$ in the group generated by the scalars and the signed permutation matrices, for a suitable character $\chi$. On an orbit whose stabilizer is not contained in $\ker\chi$ all $e(b)$ vanish. Choosing one vector in each of the other orbits, $X_\varepsilon$ is the quotient of the free $\F$-module on these representatives by the relations (R4), one for each point of $\mathbf P^2(\F_N)$.

\subsection{Hecke operators}
For a prime $\ell\ne N$ put $s_1=\diag(1,1,\ell)$ and $s_2=\diag(1,\ell,\ell)$. For $k=1,2$ write $\Gamma s_k\Gamma=\bigsqcup_i\Gamma t_i$. The Hecke operator
\[
T(\ell,k)\bigl([A]\otimes1\bigr)=\sum_i\varepsilon(t_i)\,[t_iA]\otimes1
\]
is well defined on $X_\varepsilon$ \cite{AS}, and the operators $T(\ell,k)$ for $\ell\nmid N$ commute. The scalar matrix $\ell$ acts on $X_\varepsilon$ by $\varepsilon(\ell)$, since scalars act trivially on $\St$. A system of eigenvalues $\varphi=(a(\ell,1),a(\ell,2))_{\ell\nmid pN}$ \emph{occurs} in $X_\varepsilon$ if $X_\varepsilon\otimes\overline\F_p$ contains a nonzero vector $v$ with $T(\ell,k)v=a(\ell,k)v$ for all $\ell\nmid pN$ and $k=1,2$.

\begin{lemma}\label[lemma]{lem:hermite}
Let $D_1(\ell)$ be the set of upper triangular integral matrices
\[
\begin{pmatrix} d_1&a&b\\0&d_2&c\\0&0&d_3\end{pmatrix},\qquad d_1d_2d_3=\ell,\quad 0\le a<d_2,\quad 0\le b,c<d_3,
\]
and let $D_2(\ell)$ be the set consisting of $\diag(\ell,\ell,1)$, the matrices $\begin{psmallmatrix}\ell&0&0\\0&1&c\\0&0&\ell\end{psmallmatrix}$ with $0\le c<\ell$, and the matrices $\begin{psmallmatrix}1&a&b\\0&\ell&0\\0&0&\ell\end{psmallmatrix}$ with $0\le a,b<\ell$. Then $\Gamma s_k\Gamma=\bigsqcup_{t\in D_k(\ell)}\Gamma t$ for $k=1,2$. Both sets have $\ell^2+\ell+1$ elements, and $\varepsilon(t)=\varepsilon(t_{33})$.
\end{lemma}

\begin{proof}
Let $S_1(\ell)$ be the set of $M\in S$ with $\det M=\ell$, and $S_2(\ell)$ the set of $M\in S$ with $\det M=\ell^2$ and $\ell M^{-1}$ integral. Both are stable under left and right multiplication by $\Gamma$, and $\Gamma s_k\Gamma\subset S_k(\ell)$.

Let $M\in S_k(\ell)$. There is $\gamma\in\GL_3(\Z)$ such that $H=\gamma M$ is in Hermite normal form, that is, upper triangular with positive diagonal and with the entries above the diagonal reduced modulo the diagonal entry of their column, and $H$ is unique. Since $\det H$ and $\det M$ are both positive, $\gamma\in\SL_3(\Z)$. Modulo $N$ the matrix $M$ is invertible with bottom row $(0,0,m_{33})$, so $M^{-1}$ has bottom row $(0,0,m_{33}^{-1})$ modulo $N$, and the bottom row of $\gamma=HM^{-1}$ is congruent to $(0,0,h_{33}m_{33}^{-1})$. Hence $\gamma\in\Gamma$. The Hermite forms of determinant $\ell$ are the elements of $D_1(\ell)$. For a Hermite form $H$ of determinant $\ell^2$, the matrix $\ell H^{-1}$ is integral exactly when $H$ has rank one modulo $\ell$, and a direct check shows that these are the elements of $D_2(\ell)$. Therefore $S_k(\ell)=\bigsqcup_{t\in D_k(\ell)}\Gamma t$.

The number of cosets in $\Gamma s_k\Gamma$ is the index of $\Gamma\cap s_k^{-1}\Gamma s_k$ in $\Gamma$. This intersection consists of the $\gamma\in\Gamma$ whose reduction modulo $\ell$ lies in a maximal parabolic subgroup of $\SL_3(\F_\ell)$, the stabilizer of a line or of a plane. The reduction $\Gamma\to\SL_3(\F_\ell)$ is surjective because $\SL_3(\Z)\to\SL_3(\Z/N\ell)$ is surjective. Hence $\Gamma s_k\Gamma$ consists of $\ell^2+\ell+1=|D_k(\ell)|$ cosets, all contained in $S_k(\ell)$, and $\Gamma s_k\Gamma=S_k(\ell)$.
\end{proof}

To evaluate $T(\ell,k)$ on $e(b)$ we choose $A\in\SL_3(\Z)$ with bottom row congruent to $b$ and write each $[tA]$, $t\in D_k(\ell)$, as a sum of unimodular symbols. The following lemma is the step of the algorithm of Ash and Rudolph \cite{AR}. For an integral matrix $M$ let $M_i(w)$ be the matrix obtained by replacing the $i$-th column of $M$ by $w$.

\begin{lemma}\label[lemma]{lem:ar}
Let $M$ be an integral $3\times3$ matrix with $D=|\det M|>1$. There is $w\in\Z^3\smallsetminus\{0\}$ such that the entries of $y=\adj(M)w$ satisfy $|y_i|<D$. For such $w$
\[
[M]=[M_1(w)]+[M_2(w)]+[M_3(w)],\qquad |\det M_i(w)|=|y_i|<D .
\]
\end{lemma}

\begin{proof}
The lattice $\adj(M)\Z^3$ has covolume $|\det\adj(M)|=D^2$, and the open cube $(-D,D)^3$ has volume $8D^3>2^3D^2$. By Minkowski's theorem the cube contains a nonzero lattice point $y=\adj(M)w$. By Cramer's rule $\det M_i(w)=y_i$, and the displayed identity is (MS4), where the terms with $y_i=0$ vanish by (MS1).
\end{proof}

Repeating the lemma, after dividing each column by the greatest common divisor of its entries by (MS2), writes $[tA]$ as a sum of unimodular symbols $[U]$, and each of them contributes $e(\text{bottom row of }U)$. In the computations $w$ is chosen among small combinations of an LLL-reduced basis \cite{LLL} of $\adj(M)\Z^3$, as in \cite{Gunnells}, so that the determinants decrease roughly like $D\mapsto D^{2/3}$.

\section{From Steinberg homology to Galois representations}\label{sec:bridge}

This section follows \cite[Section~4]{ShaskaL38}, with the character $\varepsilon$ in place of the weight and with coefficients of characteristic $2$ or $3$. Throughout it $p\in\{2,3\}$, and $d=4$ if $p=2$ and $d=3$ if $p=3$, so that $(\Z/d)^\times=\{\pm1\}$. For a prime $\ell\nmid pN$ let $\eta_\ell=\pm1$ be the sign with $\eta_\ell\ell\equiv1$ modulo $d$. We write $e_3=(0,0,1)$, and matrices act on row vectors from the right. At a prime $\ell$, $\Frob_\ell$ denotes a geometric Frobenius element. Let $\omega\colon\Gal(\overline\Q/\Q)\to\F_p^\times$ be the character, unramified outside $p$, with $\omega(\Frob_\ell)=\ell$ for $\ell\ne p$, the inverse of the cyclotomic character modulo $p$. We also regard $\varepsilon$ as the character of $\Gal(\overline\Q/\Q)$, unramified outside $N$, with $\varepsilon(\Frob_\ell)=\varepsilon(\ell)$.

Let $K=\prod_vK_v\subset\GL_3(\A_f)$ with
\begin{gather*}
K_p=\ker\bigl(\GL_3(\Z_p)\to\GL_3(\Z/d)\bigr),\qquad K_N=\{k\in\GL_3(\Z_N):e_3k\equiv e_3\pmod N\},\\
K_v=\GL_3(\Z_v)\quad(v\ne p,N).
\end{gather*}
Let $\Dsym=\GL_3(\R)/\R_{>0}O(3)$, which is connected and diffeomorphic to $\SL_3(\R)/\SO(3)$, and
\[
X_K=\GL_3(\Q)\backslash\bigl(\Dsym\times\GL_3(\A_f)/K\bigr),
\]
the locally symmetric space of \cite{Scholze}.

\begin{lemma}\label[lemma]{lem:XK}
Let $\Lambda=\GL_3(\Q)\cap K$. Then
\[
\Lambda=\{\gamma\in\SL_3(\Z):\gamma\equiv1\pmod d,\ e_3\gamma\equiv e_3\pmod N\},
\]
$\Lambda$ is a torsion-free normal subgroup of $\Gamma$ on which $\varepsilon$ is trivial, the group $K$ is neat, and $X_K=\Lambda\backslash\Dsym$. In particular $H^i(X_K,\F)=H^i(\Lambda,\F)$.
\end{lemma}

\begin{proof}
An element of $\GL_3(\Q)\cap K$ lies in $\GL_3(\Z)$, so its determinant is $\pm1$, and it is congruent to $1$ modulo $d$ because of $K_p$. Since $d\ge3$, the determinant is $1$. This gives the description of $\Lambda$, which is torsion-free because it is contained in the principal congruence subgroup of level $d\ge3$. It is the intersection of the kernels of $\gamma\mapsto\gamma_{33}$ modulo $N$ on $\Gamma$ and of the reduction modulo $d$, so it is normal in $\Gamma$. The eigenvalues of an element of $K_p$ are congruent to $1$ modulo $d$, and a root of unity in $\overline\Q_p$ congruent to $1$ modulo $d$ is $1$. Hence $K$ is neat. Next, $\det K=(1+d\Z_p)\times\prod_{v\ne p}\Z_v^\times$ and $\widehat\Z^\times=\{\pm1\}\cdot\det K$, so $\Q^\times\det K=\A_f^\times$. By strong approximation for $\SL_3$, the set $\GL_3(\Q)\backslash\GL_3(\A_f)/K$ is in bijection with $\Q^\times\backslash\A_f^\times/\det K$, which is a single point. As $\Dsym$ is connected, $X_K=\Lambda\backslash\Dsym$, and since $\Dsym$ is contractible and $\Lambda$ acts freely, $H^i(X_K,\F)=H^i(\Lambda,\F)$.
\end{proof}

For $\ell\nmid pN$ and $k\in\{1,2,3\}$ let $t^{(k)}_\ell\in\GL_3(\A_f)$ be the element equal to $\diag(\ell,\dots,\ell,1,\dots,1)$, with $k$ entries $\ell$, at the place $\ell$ and to $1$ elsewhere. Write $T_{k,\ell}$ for the double-coset operator on $H^*(X_K,\F)$ defined by the characteristic function of $Kt^{(k)}_\ell K$. Put
\begin{align*}
\Delta_k&=\GL_3(\Q)\cap Kt^{(k)}_\ell K\\
&=\{g\in M_3(\Z):\ \Z^3/\Z^3g\cong(\Z/\ell)^k,\ g\equiv1\pmod d,\ e_3g\equiv e_3\pmod N\},
\end{align*}
where $\Z^3g$ is the lattice spanned by the rows of $g$. The second description holds because $g\in K_v$ for $v\ne\ell$ and $g\in\GL_3(\Z_\ell)t^{(k)}_\ell\GL_3(\Z_\ell)$ force $g$ to be integral with $\Z^3/\Z^3g\cong(\Z/\ell)^k$. The set $\Delta_k$ depends on $\ell$, and it is stable under multiplication by $\Lambda$ on both sides. Let $\Delta_k^{-1}$ be the set of the inverses of its elements. Let
\[
Y=H_0(\Lambda,\St\otimes\F),
\]
and let $\pi\colon Y\to X_\varepsilon$ be the natural surjection, which exists because $\varepsilon$ is trivial on $\Lambda$. For $a\in Y$ with a lift $\tilde a\in\St\otimes\F$, let $T^\Lambda_{k,\ell}\,a$ be the class of $\sum_gg\tilde a$, where $g$ runs over a set of representatives of $\Lambda\backslash\Delta_k$, and let $\check T^\Lambda_{k,\ell}\,a$ be the class of $\sum_hh\tilde a$, where $h$ runs over a set of representatives of $\Lambda\backslash\Delta_k^{-1}$. These sets of cosets are finite by the next lemma. The operators are well defined. Replacing a representative $g$ by $\lambda g$ with $\lambda\in\Lambda$ does not change the class of $g\tilde a$. Replacing $\tilde a$ by $\tilde a+\lambda b-b$ changes the sum by $\sum_gg\lambda b-\sum_ggb$, and the elements $g\lambda$ are again a set of representatives.

\begin{lemma}\label[lemma]{lem:compare}
Let $\ell\nmid pN$ be a prime.
\begin{enumerate}[label=(\alph*)]
\item For $k\in\{1,2\}$ and $g\in\Delta_k$, exactly one of $\pm g$ lies in $\Gamma s_k\Gamma$, and $\Lambda g\mapsto\Gamma(\pm g)$ is a bijection $\Lambda\backslash\Delta_k\to\Gamma\backslash\Gamma s_k\Gamma$. Hence $\pi\circ T^\Lambda_{k,\ell}=T(\ell,k)\circ\pi$.
\item $\Delta_3=\Lambda z=z\Lambda$ for every $z\in\Delta_3$. The operator $T^\Lambda_{3,\ell}$ is invertible, and $\pi\circ T^\Lambda_{3,\ell}=\varepsilon(\ell)\,\pi$.
\item $\Delta_1^{-1}=z^{-1}\Delta_2$ and $\Delta_2^{-1}=z^{-1}\Delta_1$ for $z\in\Delta_3$. Hence
\[
\check T^\Lambda_{1,\ell}=(T^\Lambda_{3,\ell})^{-1}T^\Lambda_{2,\ell},\qquad
\check T^\Lambda_{2,\ell}=(T^\Lambda_{3,\ell})^{-1}T^\Lambda_{1,\ell},\qquad
\check T^\Lambda_{3,\ell}=(T^\Lambda_{3,\ell})^{-1}.
\]
\end{enumerate}
\end{lemma}

\begin{proof}
(a) As in the proof of \cref{lem:hermite}, $\Gamma s_k\Gamma$ is the set $S_k(\ell)$ of all $M\in S$ with $\det M=\ell^k$ and $\Z^3/\Z^3M\cong(\Z/\ell)^k$. An element $g\in\Delta_k$ has determinant $\pm\ell^k$, and the one of $\pm g$ with positive determinant lies in $S_k(\ell)$. Let $t\in S_k(\ell)$. Choose $\eta=\pm1$ with $\eta\ell^k\equiv1$ modulo $d$, so that $\det(\eta t)\equiv1$ modulo $d$. Since $\SL_3(\Z)\to\SL_3(\Z/dN)$ is surjective, there is $\gamma\in\SL_3(\Z)$ with $\gamma\equiv(\eta t)^{-1}$ modulo $d$ and $e_3\gamma\equiv(\eta t_{33})^{-1}e_3$ modulo $N$. Then $\gamma\in\Gamma$, and $g=\eta\gamma t$ lies in $\Delta_k$ and maps to $\Gamma t$. If $g,g'\in\Delta_k$ have the same image, then $g'=\pm\gamma g$ with $\gamma\in\Gamma$. Modulo $d$ this gives $\gamma\equiv\pm1$, and $\det\gamma=1$ excludes the sign $-1$ because $d\ge3$. Hence $g'=\gamma g$, $e_3\gamma\equiv e_3$ modulo $N$, and $\gamma\in\Lambda$. For the last assertion let $\tilde a$ be a lift of $a\in Y$. For $g\in\Delta_k$ we have $\varepsilon(\pm g)=\varepsilon(\pm1)=1$, and $-g$ acts on $\St$ as $g$ does. By the bijection, both $\pi(T^\Lambda_{k,\ell}a)$ and $T(\ell,k)\pi(a)$ are the class of $\sum_gg\tilde a$ in $X_\varepsilon$.

(b) If $g\in\Delta_3$ then $\Z^3g=\ell\Z^3$, so $g=\ell u$ with $u\in\GL_3(\Z)$. For $g,g'\in\Delta_3$ the matrix $g'g^{-1}$ lies in $\GL_3(\Z)$, is congruent to $1$ modulo $d$ and fixes $e_3$ modulo $N$, so it lies in $\Lambda$ by \cref{lem:XK}. Choose $\gamma\in\SL_3(\Z)$ with $\gamma\equiv1$ modulo $d$ and $e_3\gamma\equiv(\eta_\ell\ell)^{-1}e_3$ modulo $N$. Then $z_\ell=\eta_\ell\ell\gamma$ lies in $\Delta_3$, so $\Delta_3=\Lambda z_\ell$. As $\gamma\in\Gamma$ normalizes $\Lambda$, also $\Delta_3=z_\ell\Lambda$, and $T^\Lambda_{3,\ell}$ is the invertible operator induced by $\tilde a\mapsto z_\ell\tilde a=\gamma\tilde a$. In $X_\varepsilon$ the class of $\gamma\tilde a$ is $\varepsilon(\gamma)^{-1}=\varepsilon(\eta_\ell\ell)=\varepsilon(\ell)$ times the class of $\tilde a$.

(c) Let $g\in\Delta_1$ and $z=\ell u\in\Delta_3$. Then $\ell g^{-1}=\pm\adj g$ is integral with $\Z^3/\Z^3(\ell g^{-1})\cong(\Z/\ell)^2$, and $zg^{-1}=u\,(\ell g^{-1})$ has the same property. It is congruent to $1$ modulo $d$ and fixes $e_3$ modulo $N$, since $z$ and $g$ do. Hence $zg^{-1}\in\Delta_2$, that is, $\Delta_1^{-1}\subseteq z^{-1}\Delta_2$. In the same way $zg^{-1}\in\Delta_1$ for $g\in\Delta_2$, so $\Delta_2^{-1}\subseteq z^{-1}\Delta_1$. Conjugation by $z$ preserves $\Delta_1$ and $\Delta_2$, because $z$ is a scalar multiple of an element of $\Gamma$ congruent to $1$ modulo $d$. Taking inverses in the second inclusion therefore gives $\Delta_2\subseteq\Delta_1^{-1}z=z\Delta_1^{-1}$, and with the first inclusion $\Delta_1^{-1}=z^{-1}\Delta_2$. Similarly $\Delta_2^{-1}=z^{-1}\Delta_1$, and $\Delta_3^{-1}=z^{-1}\Lambda$. If $g$ runs over representatives of $\Lambda\backslash\Delta_2$, then $z^{-1}g$ runs over representatives of $\Lambda\backslash z^{-1}\Delta_2$, since $z$ normalizes $\Lambda$. This gives the three formulas.
\end{proof}

The set $\Delta_k$ is a single double coset $\Lambda g\Lambda$. For $k=3$ this is \cref{lem:compare}(b). For $k=1,2$ the map $g\mapsto\Z^3g$ identifies $\Lambda\backslash\Delta_k$ with the set of lattices $L\subset\Z^3$ with $\Z^3/L\cong(\Z/\ell)^k$, by \cref{lem:compare}(a) and the proof of \cref{lem:hermite}, and $\Lambda$, whose image in $\GL_3(\F_\ell)$ is $\SL_3(\F_\ell)$, permutes these lattices transitively. Under the identification of \cref{lem:XK}, $T_{k,\ell}$ acts on $H^*(\Lambda,\F)$ as the classical Hecke operator of the double coset $\Delta_k$ \cite[\S3.1]{Shimura}.

\begin{lemma}[Borel--Serre duality]\label[lemma]{lem:duality}
There is an isomorphism $H^3(\Lambda,\F)\cong Y$ under which the cohomological Hecke operators $T_{k,\ell}$, $k\in\{1,2,3\}$, correspond either to the operators $T^\Lambda_{k,\ell}$, or to the operators $\check T^\Lambda_{k,\ell}$, the same alternative holding for all $k$ and all $\ell\nmid pN$.
\end{lemma}

\begin{proof}
This is \cite[Lemma~4.5]{ShaskaL38} with $\F$ in place of $\F_2$. We repeat the argument, because orientations now matter. Let $\overline{\Dsym}$ be the Borel--Serre bordification of $\Dsym$ \cite{BS}. It is a contractible manifold with corners with an action of $\GL_3(\Q)$. Its boundary $\partial\overline{\Dsym}$ is homotopy equivalent to the Tits building of $\Q^3$, compatibly with the action of $\GL_3(\Q)$. For every torsion-free arithmetic subgroup $\Gamma'$ of $\SL_3(\Z)$ the quotient $B_{\Gamma'}=\Gamma'\backslash\overline{\Dsym}$ is a compact manifold with corners of dimension $5$ whose interior is $\Gamma'\backslash\Dsym$ \cite[\S\S7--8]{BS}. The matrix $-1\in O(3)$ acts trivially on $\Dsym$, so every $g\in\GL_3(\Q)$ acts on $\overline{\Dsym}$ as an element of the connected group of real matrices of positive determinant, and preserves a fixed orientation of $\overline{\Dsym}$. Thus every $B_{\Gamma'}$ is oriented, with a fundamental class $[B_{\Gamma'}]$ in $H_5(B_{\Gamma'},\partial B_{\Gamma'};\Z)$.

Since $\overline{\Dsym}$ is contractible, $H_j(\overline{\Dsym},\partial\overline{\Dsym};\F)\cong\tilde H_{j-1}(\partial\overline{\Dsym};\F)$, which is $\St\otimes\F$ for $j=2$ and zero otherwise, compatibly with $\GL_3(\Q)$. The relative chain complex $C_\bullet=C_\bullet(\overline{\Dsym},\partial\overline{\Dsym};\F)$ consists of free $\F[\Gamma']$-modules and $(C_\bullet)_{\Gamma'}=C_\bullet(B_{\Gamma'},\partial B_{\Gamma'};\F)$, so the spectral sequence $H_i(\Gamma',H_j(C_\bullet))\Rightarrow H_{i+j}\bigl((C_\bullet)_{\Gamma'}\bigr)$ \cite[Chapter~VII]{Brown} degenerates and gives an isomorphism
\[
\Phi_{\Gamma'}\colon H_0(\Gamma',\St\otimes\F)\xrightarrow{\ \sim\ }H_2(B_{\Gamma'},\partial B_{\Gamma'};\F).
\]
Lefschetz duality gives an isomorphism
\[
D_{\Gamma'}\colon H^3(\Gamma',\F)=H^3(B_{\Gamma'};\F)\xrightarrow{\ \sim\ }H_2(B_{\Gamma'},\partial B_{\Gamma'};\F),\qquad a\mapsto a\cap[B_{\Gamma'}].
\]
The isomorphism of the lemma is $\Phi_\Lambda^{-1}\circ D_\Lambda$.

Let $\Gamma''\subset\Gamma'$ be of finite index and $c\colon B_{\Gamma''}\to B_{\Gamma'}$ the covering. On relative chains the transfer $c^!$ sums the lifts of a chain, so under $\Phi$ it becomes $a\mapsto\sum_{\gamma\in\Gamma''\backslash\Gamma'}\gamma a$ from $H_0(\Gamma',-)$ to $H_0(\Gamma'',-)$, and $c_*$ becomes the natural projection. For $g\in\GL_3(\Q)$, the homeomorphism $B_{\Gamma'}\to B_{g\Gamma'g^{-1}}$, $x\mapsto gx$, becomes $a\mapsto ga$, and it maps $[B_{\Gamma'}]$ to $[B_{g\Gamma'g^{-1}}]$ because $g$ preserves the orientation. Since $c^![B_{\Gamma'}]=[B_{\Gamma''}]$, the projection formula gives $D_{\Gamma''}\circ c^*=c^!\circ D_{\Gamma'}$ and $D_{\Gamma'}\circ\operatorname{tr}_c=c_*\circ D_{\Gamma''}$, where $\operatorname{tr}_c$ is the cohomological transfer.

Let $g\in\Delta_k$ and $\Lambda_g=\Lambda\cap g^{-1}\Lambda g$, and let $c_1,c_2\colon B_{\Lambda_g}\to B_\Lambda$ be the maps induced by $x\mapsto x$ and $x\mapsto gx$. The Hecke operator of $\Lambda g\Lambda$ on $H^3(\Lambda,\F)$ is $\operatorname{tr}_{c_1}\circ c_2^*$ or $\operatorname{tr}_{c_2}\circ c_1^*$, according to the normalization. Factor $c_2$ as the homeomorphism $B_{\Lambda_g}\to B_{g\Lambda_gg^{-1}}$, $x\mapsto gx$, followed by the covering $B_{g\Lambda_gg^{-1}}\to B_\Lambda$. By the preceding paragraph, $D\circ\operatorname{tr}_{c_1}\circ c_2^*=c_{1*}\circ c_2^!\circ D$, and on Steinberg coinvariants $c_{1*}\circ c_2^!$ is
\[
a\longmapsto\sum_{\gamma\in g\Lambda_gg^{-1}\backslash\Lambda}g^{-1}\gamma\,a .
\]
The elements $g^{-1}\gamma$ represent the cosets in $\Lambda\backslash\Lambda g^{-1}\Lambda$, since $\Lambda g^{-1}\gamma=\Lambda g^{-1}\gamma'$ if and only if $\gamma'\gamma^{-1}\in g\Lambda g^{-1}\cap\Lambda=g\Lambda_gg^{-1}$. Hence $\operatorname{tr}_{c_1}\circ c_2^*$ corresponds to the homological operator of $\Delta_k^{-1}$, which is $\check T^\Lambda_{k,\ell}$, and in the same way $\operatorname{tr}_{c_2}\circ c_1^*$ corresponds to $T^\Lambda_{k,\ell}$. Since the normalization is the same for all $k$ and $\ell$, this proves the lemma.
\end{proof}

Let $\Sigma=\{p,N\}$, and let $\TT_\Sigma=\F[T_{1,\ell},T_{2,\ell},T_{3,\ell}^{\pm1}:\ell\notin\Sigma]$ be the spherical Hecke algebra away from $\Sigma$, acting on $H^i(X_K,\F)$ through the double cosets $Kt^{(k)}_\ell K$. It is commutative, and it is a polynomial algebra in the $T_{1,\ell}$, $T_{2,\ell}$ over the Laurent polynomials in the $T_{3,\ell}$. In the Hecke algebra of $\GL_3(\Q_\ell)$ the map $f\mapsto f^\vee$, $f^\vee(x)=f(x^{-1})$, is an automorphism, which sends the double coset of $t^{(k)}_\ell$ to that of its inverse. Let $s$ be the resulting involution of $\TT_\Sigma$. Thus
\[
s(T_{1,\ell})=T_{3,\ell}^{-1}T_{2,\ell},\qquad s(T_{2,\ell})=T_{3,\ell}^{-1}T_{1,\ell},\qquad s(T_{3,\ell})=T_{3,\ell}^{-1}.
\]

\begin{lemma}\label[lemma]{lem:commute}
The operators $T^\Lambda_{k,\ell}$, for $k\in\{1,2,3\}$ and $\ell\nmid pN$, commute with each other. Hence $T_{k,\ell}\mapsto T^\Lambda_{k,\ell}$ makes $Y$ a $\TT_\Sigma$-module, and $Y$ is isomorphic to $H^3(X_K,\F)$ either as a $\TT_\Sigma$-module, or after twisting the action on one side by $s$. The map $\pi$ is a homomorphism of $\TT_\Sigma$-modules when $T_{1,\ell}$, $T_{2,\ell}$, $T_{3,\ell}$ act on $X_\varepsilon$ by $T(\ell,1)$, $T(\ell,2)$, $\varepsilon(\ell)$.
\end{lemma}

\begin{proof}
By \cref{lem:XK,lem:duality}, the operators $T^\Lambda_{k,\ell}$, or the operators $\check T^\Lambda_{k,\ell}$, correspond to the commuting operators $T_{k,\ell}$ on $H^3(X_K,\F)$. In the second case \cref{lem:compare}(c) expresses the $T^\Lambda_{k,\ell}$ through the $\check T^\Lambda_{k,\ell}$ by the same formulas, so they commute as well, and the action of $t\in\TT_\Sigma$ on $H^3(X_K,\F)$ corresponds to the action of $s(t)$ on $Y$. The statement on $\pi$ is \cref{lem:compare}(a) and (b).
\end{proof}

\begin{theorem}[Scholze {\cite[Theorem~1.0.3 and Corollary~5.4.3]{Scholze}}]\label{thm:scholze}
There is $s_0\in\{1,s\}$ with the following property. Let $\psi\colon\TT_\Sigma\to\overline\F_p$ be a homomorphism such that $H^i(X_K,\F)\otimes\overline\F_p$ contains a nonzero vector on which $\TT_\Sigma$ acts through $\psi$, and put $\psi_0=\psi\circ s_0$. Then there is a continuous semisimple representation $\rho_\psi\colon\Gal(\overline\Q/\Q)\to\GL_3(\overline\F_p)$, unramified outside $\Sigma$, such that, for every prime $\ell\notin\Sigma$,
\[
\det\bigl(1-X\rho_\psi(\Frob_\ell)\bigr)=1-\ell\,\psi_0(T_{1,\ell})X+\ell^3\psi_0(T_{2,\ell})X^2-\ell^6\psi_0(T_{3,\ell})X^3.
\]
\end{theorem}

For the totally real field $\Q$, the theorem of \cite{Scholze} is proved under the assumption of Arthur's classification \cite{Arthur}, which is unconditional by \cite{MW,AGIKMS,HalleckDube}, as recalled in the Introduction. In \cite[\S5.4]{Scholze}, let $e_k$ denote the $k$-th elementary symmetric polynomial in the normalized Satake parameters. For $\GL_3$, the coefficient of $X^k$ in Scholze's polynomial for geometric Frobenius is the eigenvalue of $(-1)^k\ell^{2k}e_k$. The cocharacter defining $t^{(k)}_\ell$ is minuscule, so the normalized Satake transform of the double-coset operator $T_{k,\ell}$ is $\ell^{k(3-k)/2}e_k$ \cite[\S3]{Gross}. With the opposite convention for the Satake parameters, which replaces them by their inverses, $\ell^{k(3-k)/2}e_k$ is the transform of $s(T_{k,\ell})$. In both cases $\ell^{2k}e_k$ is the transform of $\ell^{k(k+1)/2}s_0(T_{k,\ell})$, with $s_0=1$ or $s_0=s$, and this gives the formula of \cref{thm:scholze}.

\begin{theorem}\label{thm:attached}
Let $p\in\{2,3\}$, and let $\varphi=(a(\ell,1),a(\ell,2))_\ell$ be a system of eigenvalues occurring in $X_\varepsilon$. Then there is a continuous semisimple representation $\rho_\varphi\colon\Gal(\overline\Q/\Q)\to\GL_3(\overline\F_p)$, unramified outside $pN$, such that for every prime $\ell\nmid pN$ the characteristic polynomial of $\rho_\varphi(\Frob_\ell)$ is
\[
P_\ell(X)=X^3-a(\ell,1)X^2+\ell\,a(\ell,2)X-\ell^3\varepsilon(\ell).
\]
\end{theorem}

\begin{proof}
Let $\TT_\Sigma$ act on $H^3(X_K,\F)$, on $Y$ and on $X_\varepsilon$ as in \cref{lem:commute}, and let $\psi\colon\TT_\Sigma\to\overline\F_p$ be the homomorphism with $\psi(T_{1,\ell})=a(\ell,1)$, $\psi(T_{2,\ell})=a(\ell,2)$ and $\psi(T_{3,\ell})=\varepsilon(\ell)$. For a $\TT_\Sigma$-module $M$ of finite dimension over $\F$ and a homomorphism $\theta\colon\TT_\Sigma\to\overline\F_p$, let $M[\theta]$ be the generalized eigenspace of $\theta$ in $M\otimes\overline\F_p$, the space of vectors killed by a power of $t-\theta(t)$ for every $t\in\TT_\Sigma$. Since $\TT_\Sigma$ is commutative, $M\otimes\overline\F_p$ is the direct sum of the spaces $M[\theta]$, and $M[\theta]\ne0$ exactly when $M\otimes\overline\F_p$ contains a nonzero vector on which $\TT_\Sigma$ acts through $\theta$. A surjective homomorphism $M\to M'$ maps $M[\theta]$ onto $M'[\theta]$.

By assumption $X_\varepsilon[\psi]\ne0$. Since $\pi$ is surjective, $Y[\psi]\ne0$, and by \cref{lem:commute} $H^3(X_K,\F)[\psi']\ne0$ for $\psi'=\psi$ or $\psi'=\psi\circ s$. \Cref{thm:scholze} gives $\rho_{\psi'}$, and its formula holds with $\psi'_0=\psi'\circ s_0$, which is again $\psi$ or $\psi\circ s$ because $s$ is an involution.

Let $\alpha_1,\alpha_2,\alpha_3$ be the roots of $P_\ell$. Their elementary symmetric functions are $a(\ell,1)$, $\ell\,a(\ell,2)$ and $\ell^3\varepsilon(\ell)$. If $\psi'_0=\psi$, the eigenvalues of $\rho_{\psi'}(\Frob_\ell)$ have the elementary symmetric functions $\ell\,a(\ell,1)$, $\ell^3a(\ell,2)$ and $\ell^6\varepsilon(\ell)$, so they are the $\ell\alpha_i$, and $\rho_\varphi=\rho_{\psi'}\otimes\omega^{-1}$ has the required property. If $\psi'_0=\psi\circ s$, then $\psi'_0$ takes the values $\varepsilon(\ell)^{-1}a(\ell,2)$, $\varepsilon(\ell)^{-1}a(\ell,1)$ and $\varepsilon(\ell)^{-1}$ at $T_{1,\ell}$, $T_{2,\ell}$, $T_{3,\ell}$, and the eigenvalues of $\rho_{\psi'}(\Frob_\ell)$ have the elementary symmetric functions $\ell\,\varepsilon(\ell)^{-1}a(\ell,2)$, $\ell^3\varepsilon(\ell)^{-1}a(\ell,1)$ and $\ell^6\varepsilon(\ell)^{-1}$. These are the elementary symmetric functions of the $\ell^3/\alpha_i$. In this case let $\rho_\varphi=\rho_{\psi'}^\vee\otimes\omega^3$, where $\rho_{\psi'}^\vee$ is the contragredient. In both cases $\rho_\varphi$ is continuous, semisimple and unramified outside $pN$, and $\rho_\varphi(\Frob_\ell)$ has the eigenvalues $\alpha_i$ for every $\ell\nmid pN$.
\end{proof}

\section{Duality and unitary systems}

\begin{proposition}\label[proposition]{prop:dual}
If $\varphi=(a(\ell,1),a(\ell,2))_\ell$ occurs in $X_\varepsilon$, then the system
\[
\varphi^\vee=\bigl(\varepsilon(\ell)^{-1}a(\ell,2),\ \varepsilon(\ell)^{-1}a(\ell,1)\bigr)_\ell
\]
occurs in $X_{\varepsilon^{-1}}$.
\end{proposition}

\begin{proof}
Sending a proper nonzero subspace of $\Q^3$ to its orthogonal complement for the standard bilinear form is an order-reversing bijection of the Tits building of $\Q^3$ onto itself, and it carries the action of $g\in\GL_3(\Q)$ to that of $g^{-T}$. Let $(v_1,v_2,v_3)$ be a basis of $\Q^3$ with dual basis $(w_1,w_2,w_3)$. The bijection maps the line $\langle v_i\rangle$ to the plane $\langle w_j,w_k\rangle$ and the plane $\langle v_i,v_j\rangle$ to the line $\langle w_k\rangle$, where $\{i,j,k\}=\{1,2,3\}$. Thus it maps the apartment of the basis $(v_i)$ onto the apartment of the basis $(w_i)$, by a rule which is the same for every basis. It therefore induces an automorphism $\mathcal D$ of $\St$ with $\mathcal D(gm)=g^{-T}\mathcal D(m)$ for $g\in\GL_3(\Q)$ and $\mathcal D([A])=c\,[A^{-T}]$ for all $A\in\GL_3(\Q)$, with a sign $c=\pm1$ that does not depend on $A$. Replacing $\mathcal D$ by $c\,\mathcal D$, we may assume that $c=1$.

Let $\delta=\diag(1,1,N)$ and $g'=\delta g^{-T}\delta^{-1}$ for $g\in\GL_3(\Q)$. For $\gamma\in\Gamma$ the entries $(\gamma^{-T})_{13}=(\gamma^{-1})_{31}$ and $(\gamma^{-T})_{23}=(\gamma^{-1})_{32}$ are divisible by $N$, so $\gamma'\in\Gamma$ and $\gamma'_{33}=(\gamma^{-1})_{33}\equiv\gamma_{33}^{-1}$ modulo $N$. The same computation gives $(t')_{33}\equiv t_{33}^{-1}$ modulo $N$ for $t\in S$ of determinant prime to $N$. Hence
\[
\Theta\colon X_\varepsilon\to X_{\varepsilon^{-1}},\qquad [A]\otimes1\mapsto[\delta A^{-T}]\otimes1,
\]
is well defined, since $\Theta([\gamma A]\otimes1)=[\gamma'\delta A^{-T}]\otimes1=\varepsilon(\gamma)^{-1}\Theta([A]\otimes1)$, and it is an isomorphism with inverse of the same form.

The automorphism $g\mapsto g'$ of $\GL_3(\Q)$ preserves $\Gamma$ and maps $s_1$ to $\diag(1,1,\ell^{-1})$. If $t_i$ runs over representatives of $\Gamma\backslash\Gamma s_1\Gamma$, then $\ell t_i'$ runs over representatives of $\Gamma\backslash\Gamma s_2\Gamma$, since $\Gamma\diag(\ell,\ell,1)\Gamma=\Gamma s_2\Gamma$, with $(\ell t_i')_{33}\equiv\ell\,(t_i)_{33}^{-1}$. As scalars act trivially on symbols,
\[
\begin{aligned}
\Theta\bigl(T(\ell,1)([A]\otimes1)\bigr)&=\sum_i\varepsilon(t_i)\,[\ell t_i'\delta A^{-T}]\otimes1\\
&=\varepsilon(\ell)\sum_i\varepsilon^{-1}(\ell t_i')\,[\ell t_i'\delta A^{-T}]\otimes1=\varepsilon(\ell)\,T(\ell,2)\,\Theta([A]\otimes1),
\end{aligned}
\]
where $T(\ell,2)$ is the operator on $X_{\varepsilon^{-1}}$. In the same way $\Theta\circ T(\ell,2)=\varepsilon(\ell)\,T(\ell,1)\circ\Theta$. If $v$ is an eigenvector for $\varphi$, then $\Theta v$ is an eigenvector for $\varphi^\vee$.
\end{proof}

From now on let $\F=\Fq$ and suppose that $\varepsilon^q=\varepsilon^{-1}$. Let $\sigma$ be the automorphism $x\mapsto x^q$ of $\overline\F_p$. The relations of \cref{lem:presentation} and the Hecke operators of $X_{\varepsilon^{-1}}$ are obtained from those of $X_\varepsilon$ by applying $\sigma$ to all coefficients, since $\sigma\circ\varepsilon=\varepsilon^{-1}$. Hence a system $\varphi'$ occurs in $X_{\varepsilon^{-1}}$ if and only if $\sigma(\varphi')$ occurs in $X_\varepsilon$. With \cref{prop:dual} this shows that if $\varphi$ occurs in $X_\varepsilon$, so does
\[
\iota(\varphi)=\sigma(\varphi^\vee)=\bigl(\varepsilon(\ell)\,a(\ell,2)^q,\ \varepsilon(\ell)\,a(\ell,1)^q\bigr)_\ell .
\]

\begin{definition}
A system $\varphi$ occurring in $X_\varepsilon$ with values in $\Fq$ is \emph{unitary} if $\iota(\varphi)=\varphi$, that is, if $a(\ell,2)=\varepsilon(\ell)\,a(\ell,1)^q$ for all $\ell\nmid pN$.
\end{definition}

For an arbitrary system $\iota(\iota(\varphi))$ is the system of the $q^2$-th powers of the values of $\varphi$, because $\varepsilon(\ell)^{q+1}=1$. Thus $\iota$ is an involution on the systems with values in $\Fq$, and for such systems the two conditions $a(\ell,2)=\varepsilon(\ell)a(\ell,1)^q$ and $a(\ell,1)=\varepsilon(\ell)a(\ell,2)^q$ are equivalent.

\begin{lemma}\label[lemma]{lem:simple}
Let $\ell_0\nmid pN$ be a prime and let $\varphi$ occur in $X_\varepsilon$. Suppose that $a(\ell_0,1)\in\Fq$ is a simple root of the characteristic polynomial of $T(\ell_0,1)$ on $X_\varepsilon$, and that $a(\ell_0,2)=\varepsilon(\ell_0)a(\ell_0,1)^q$. Then $\varphi$ has values in $\Fq$ and is unitary.
\end{lemma}

\begin{proof}
The generalized eigenspace of $T(\ell_0,1)$ for $a(\ell_0,1)$ is a line defined over $\Fq$, stable under all Hecke operators. Hence $\varphi$ has values in $\Fq$ and is the only system occurring in $X_\varepsilon$ whose value at $T(\ell_0,1)$ is $a(\ell_0,1)$. The system $\iota(\varphi)$ occurs in $X_\varepsilon$, and its value at $T(\ell_0,1)$ is $\varepsilon(\ell_0)a(\ell_0,2)^q=\varepsilon(\ell_0)^{1+q}a(\ell_0,1)^{q^2}=a(\ell_0,1)$. Therefore $\iota(\varphi)=\varphi$.
\end{proof}

\begin{lemma}\label[lemma]{lem:image}
Let $p\in\{2,3\}$, let $\varphi$ be a unitary system with values in $\Fq$, and let $\rho=\rho_\varphi$ be as in \cref{thm:attached}. Suppose that $P_\ell$ is irreducible over $\Fq$ for some $\ell$ and has three distinct roots in $\Fq$ for some other $\ell$. Then $\rho$ is absolutely irreducible, and it is conjugate to a representation with values in $\GU_3(q)$. In particular its projective image is conjugate to a subgroup of $\PGU_3(q)$. Moreover $\det\rho=\varepsilon\omega^3$, with $\omega$ and the Galois character $\varepsilon$ as in \cref{sec:bridge}.
\end{lemma}

\begin{proof}
Since the coefficients of all $P_\ell$ lie in $\Fq$, the Brauer--Nesbitt theorem shows that the semisimple representation $\rho$ is isomorphic to its conjugate under every automorphism of $\overline\F_p$ fixing $\Fq$. Let $\tau$ be the Frobenius $x\mapsto x^{q^2}$. If $\rho$ had a unique constituent of dimension one, $\tau$ would fix it, its values would lie in $\Fq$, and every $P_\ell$ would have a root in $\Fq$. If $\rho$ were a sum of three characters, $\tau$ would either fix one of them, which is excluded in the same way, or permute them cyclically. In the latter case, at each $\ell$ the three roots of $P_\ell$ either coincide or are permuted cyclically by $\tau$, and then none lies in $\Fq$. This contradicts the existence of a prime at which $P_\ell$ has three distinct roots in $\Fq$. Hence $\rho$ is absolutely irreducible. As $\rho$ is isomorphic to its $\tau$-conjugate and finite fields have trivial Brauer group, $\rho$ can be realized over $\Fq$.

Let $\alpha_1,\alpha_2,\alpha_3$ be the roots of $P_\ell$. Then $\alpha_1\alpha_2\alpha_3=\ell^3\varepsilon(\ell)$, and $\sum_{i<j}\alpha_i\alpha_j=\ell a(\ell,2)$. The polynomial with roots $\ell^2/\alpha_i$ is
\[
X^3-\frac{\ell^3a(\ell,2)}{\ell^3\varepsilon(\ell)}X^2+\frac{\ell^5a(\ell,1)}{\ell^3\varepsilon(\ell)}X-\frac{\ell^6}{\ell^3\varepsilon(\ell)}
=X^3-a(\ell,1)^qX^2+\ell\,a(\ell,2)^qX-\ell^3\varepsilon(\ell)^q,
\]
by the unitary relation and $\varepsilon^{-1}=\varepsilon^q$, and the right side is the polynomial with roots $\alpha_i^q$. Hence the representation $\rho^{(q)}$, obtained by applying $x\mapsto x^q$ to the entries of $\rho$, and $\rho^\vee\otimes\omega^2$ have the same characteristic polynomials at all $\Frob_\ell$, $\ell\nmid pN$. For $p\le3$ the character $\omega^2$ is trivial. By Chebotarev's theorem and the Brauer--Nesbitt theorem $\rho^{(q)}\cong\rho^\vee$, and since both are absolutely irreducible and realized over $\Fq$ there is $B\in\GL_3(\Fq)$ with $\rho(g)^{(q)}=B\rho(g)^{-T}B^{-1}$ for all $g$. With $H=B^{-1}$ this reads $\rho(g)^TH\rho(g)^{(q)}=H$, so the sesquilinear form $(x,y)\mapsto x^TH\bar y$ is invariant. The form with matrix $\bar H^T$ is invariant as well. Since $\rho$ is absolutely irreducible, the invariant sesquilinear forms are the multiples of one form, and $\bar H^T=cH$. Applying the involution and transposing once more gives $c^{q+1}=1$, so $c=\mu/\bar\mu$ for some $\mu\in\Fq^\times$, and $\mu H$ is Hermitian. Thus $\rho$ takes values in the unitary group of the nondegenerate Hermitian form $\mu H$, which is conjugate to $\GU_3(q)$. Finally $\det\rho(\Frob_\ell)=\ell^3\varepsilon(\ell)$ for all $\ell\nmid pN$, and $\det\rho=\varepsilon\omega^3$ by Chebotarev's theorem.
\end{proof}

\section{The eigensystems of levels \texorpdfstring{$223$}{223}, \texorpdfstring{$181$}{181} and \texorpdfstring{$281$}{281}}

We write $\F_{64}=\F_2[w]/(w^6+w^5+1)$ and $\F_{81}=\F_3[w]/(w^4+w^3-1)$. In both fields $w$ is a primitive element, and in the tables an entry $n$ stands for $w^n$ and a dash for $0$. Let $g$ be the least primitive root modulo $N$, which is $3$ for $N=223$ and $N=281$ and $2$ for $N=181$. The character $\varepsilon$ of order $m$ is defined by $\varepsilon(g)=w^{-(q^2-1)/m}$. Thus $\varepsilon(3)=w^{42}$ for $N=223$, $\varepsilon(2)=w^{72}$ for $N=181$, and $\varepsilon(3)=w^{72}$ for $N=281$. With $w^{(q^2-1)/m}$ in place of $w^{-(q^2-1)/m}$, every value $w^n$ in the tables is replaced by $w^{qn}$. We take $\ell_0=3$ for $p=2$ and $\ell_0=2$ for $p=3$. The column headed $P_\ell$ records whether $P_\ell$ is irreducible over $\Fq$ (irr), has three distinct roots in $\Fq$ (split) or has a repeated root (rep). The column ``ord'' gives the order of the companion matrix of $P_\ell$ in $\PGL_3(\Fq)$. By \cref{lem:companion} this is the order of the image of $\Frob_\ell$ in $\PGL_3$ whenever $P_\ell$ has distinct roots. It is shown in parentheses when $P_\ell$ has a repeated root.

\begin{proposition}\label[proposition]{prop:data}
\textup{(i)} For $p=2$, $N=223$ and $\varepsilon$ of order $3$, the space $X_\varepsilon$ over $\F_{64}$ has dimension $41$. The element $w$ is a simple eigenvalue of $T(3,1)$, and its system $\varphi_{223}$ has $a(3,2)=w^{50}=\varepsilon(3)a(3,1)^8$ and the values in \cref{tab:223}.
\textup{(ii)} For $p=3$, $N=181$ and $\varepsilon$ of order $10$, the space $X_\varepsilon$ over $\F_{81}$ has dimension $33$. The elements $w^{58}$ and $w^6$ are simple eigenvalues of $T(2,1)$, and their systems $\varphi_{181}$ and $\varphi_{181}'$ have $a(2,2)=w^{34}$ and $a(2,2)=w^{46}$ respectively, both equal to $\varepsilon(2)a(2,1)^9$, and the values in \cref{tab:181a,tab:181b}.
\textup{(iii)} For $p=3$, $N=281$ and $\varepsilon$ of order $10$, the space $X_\varepsilon$ over $\F_{81}$ has dimension $46$. The element $w^{18}$ is a simple eigenvalue of $T(2,1)$, and its system $\varphi_{281}$ has $a(2,2)=w^{50}=\varepsilon(2)a(2,1)^9$ and the values in \cref{tab:281}.
\end{proposition}

\begin{proof}
This is a finite computation in exact arithmetic, carried out by three implementations written independently of each other.

The first implementation reduces the generators to orbit representatives as described after \cref{lem:presentation}, solves the relations (R4) by Gaussian elimination over $\Fq$, and computes the operators $T(\ell_0,1)$ and $T(\ell_0,2)$ on $X_\varepsilon$ from \cref{lem:hermite,lem:ar}. It verifies that both operators map every defining relation to zero, that they commute, and that the result does not change when the representatives $t$ are replaced by $\gamma t$ with random $\gamma\in\Gamma$. It then finds the simple eigenvalue and the eigenvector, and computes $a(\ell,1)$ and $a(\ell,2)$ for all primes $\ell<100$.

The second implementation computes the dual space $X_\varepsilon^*$, as the space of functionals on the orbit representatives killing all relations, by an exact null space computation in GAP. The numbers of nonzero orbits, of distinct relations and the dimensions are $2166$, $4182$, $41$ for $N=223$; $1351$, $2610$, $33$ for $N=181$; and $3266$, $6393$, $46$ for $N=281$. It checks that every basis functional kills every relation, and that the transposes of $T(\ell_0,1)$ and $T(\ell_0,2)$, computed on all generators, preserve $X_\varepsilon^*$ and commute. From the matrix of $T(\ell_0,1)$ it determines all eigenvalues in $\Fq$ with their algebraic multiplicities, and for each simple one the eigenfunctional $\phi$. Since $T(\ell_0,1)$ commutes with all Hecke operators and the eigenvalue is simple, $\phi$ is an eigenfunctional of every $T(\ell,k)$, and $a(\ell,k)=\phi(T(\ell,k)e)/\phi(e)$ for every generator $e$ with $\phi(e)\neq0$. This quotient was evaluated on two different generators for every prime $\ell<100$ and $k=1,2$, with equal results. For $\ell\in\{5,7\}$ and $k=1,2$ it was checked on every generator $e$ that $\phi(T(\ell,k)e)=a(\ell,k)\phi(e)$. The third implementation, in JavaScript, builds the quotient $X_\varepsilon$ from the relations of \cref{lem:presentation} and computes $T(\ell_0,1)$ and $T(\ell_0,2)$ in two ways, from the definition and from the formula $T(\ell,k)e(b)=\sum_H\sum_Ue(bH^{-1}U)$, where $H$ runs over the Hermite representatives of \cref{lem:hermite}, the sum over $U$ is the decomposition $[H]=\sum_U[U]$ into unimodular symbols, and $bH^{-1}U$ is computed modulo $N$. For both operators and two choices of coset representatives it checks on all $N^2+N+1$ projective generators that the two computations agree and descend to the quotient. The simplicity of the eigenvalue and the action of $T(\ell_0,2)$ on its eigenline are verified in GAP on the exported matrices. For every prime $\ell<100$ the eigenvalues are obtained from the identity $\phi(T(\ell,k)x)=a(\ell,k)\phi(x)$, checked on every vector $x$ of a basis of $X_\varepsilon$.

The three implementations agree on all dimensions, on the simple eigenvalues and on all values in \cref{tab:223,tab:181a,tab:181b,tab:281}.
\end{proof}

\begin{table}[ht]\centering\small
\begin{tabular}{@{}rrrrlr@{}}\toprule $\ell$ & $a(\ell,1)$ & $a(\ell,2)$ & $\varepsilon(\ell)$ & $P_\ell$ & ord\\\midrule
3 & 1 & 50 & 42 & irr & 19\\
5 & 33 & 33 & 21 & split & 21\\
7 & 17 & 10 & 0 & split & 21\\
11 & 12 & 54 & 21 & split & 21\\
13 & 48 & 6 & 0 & split & 9\\
17 & 38 & 52 & 0 & split & 21\\
19 & 53 & 25 & 42 & split & 7\\
23 & 59 & 10 & 42 & split & 9\\
29 & 39 & 18 & 21 & irr & 19\\
31 & 22 & 29 & 42 & irr & 19\\
37 & 50 & 43 & 21 & irr & 19\\
41 & 39 & 60 & 0 & split & 7\\\bottomrule\end{tabular}\qquad
\begin{tabular}{@{}rrrrlr@{}}\toprule $\ell$ & $a(\ell,1)$ & $a(\ell,2)$ & $\varepsilon(\ell)$ & $P_\ell$ & ord\\\midrule
43 & 3 & 3 & 42 & split & 21\\
47 & 12 & 54 & 21 & split & 21\\
53 & 31 & 17 & 21 & split & 9\\
59 & 52 & 38 & 0 & split & 21\\
61 & 45 & 24 & 42 & split & 21\\
67 & 20 & 13 & 42 & split & 9\\
71 & 26 & 61 & 42 & split & 9\\
73 & 45 & 3 & 21 & split & 21\\
79 & 55 & 20 & 21 & split & 9\\
83 & 19 & 47 & 21 & split & 9\\
89 & 49 & 56 & 42 & rep & (6)\\
97 & 40 & 26 & 21 & split & 9\\\bottomrule\end{tabular}
\caption{The system of level $223$, $p=2$, $\F=\F_{64}$, $\ell_0=3$.}\label{tab:223}\end{table}

\begin{table}[ht]\centering\small
\begin{tabular}{@{}rrrrlr@{}}\toprule $\ell$ & $a(\ell,1)$ & $a(\ell,2)$ & $\varepsilon(\ell)$ & $P_\ell$ & ord\\\midrule
2 & 58 & 34 & 72 & irr & 73\\
5 & 66 & 66 & 32 & split & 16\\
7 & 4 & 76 & 40 & irr & 73\\
11 & 11 & 3 & 64 & irr & 73\\
13 & 64 & 64 & 48 & split & 20\\
17 & 76 & 4 & 40 & irr & 73\\
19 & 33 & 17 & 40 & irr & 73\\
23 & 36 & 60 & 56 & split & 80\\
29 & 6 & 70 & 16 & split & 16\\
31 & 8 & 0 & 8 & split & 20\\
37 & 50 & 2 & 32 & irr & 73\\
41 & 71 & 55 & 56 & rep & (15)\\\bottomrule\end{tabular}\qquad
\begin{tabular}{@{}rrrrlr@{}}\toprule $\ell$ & $a(\ell,1)$ & $a(\ell,2)$ & $\varepsilon(\ell)$ & $P_\ell$ & ord\\\midrule
43 & 37 & 13 & 0 & rep & (15)\\
47 & 0 & 56 & 56 & split & 20\\
53 & 26 & 18 & 24 & split & 16\\
59 & 71 & 31 & 32 & split & 80\\
61 & 9 & 41 & 40 & split & 40\\
67 & 75 & 19 & 64 & irr & 73\\
71 & 67 & 51 & 8 & irr & 73\\
73 & 50 & 50 & 0 & split & 8\\
79 & 34 & 50 & 64 & irr & 73\\
83 & 47 & 15 & 72 & irr & 73\\
89 & 36 & 44 & 40 & split & 80\\
97 & 49 & 17 & 56 & split & 10\\\bottomrule\end{tabular}
\caption{The first system of level $181$, $p=3$, $\F=\F_{81}$, $\ell_0=2$.}\label{tab:181a}\end{table}

\begin{table}[ht]\centering\small
\begin{tabular}{@{}rrrrlr@{}}\toprule $\ell$ & $a(\ell,1)$ & $a(\ell,2)$ & $\varepsilon(\ell)$ & $P_\ell$ & ord\\\midrule
2 & 6 & 46 & 72 & irr & 73\\
5 & 25 & 17 & 32 & irr & 73\\
7 & 15 & 15 & 40 & split & 40\\
11 & 12 & 12 & 64 & split & 80\\
13 & 67 & 11 & 48 & irr & 73\\
17 & 8 & 32 & 40 & split & 10\\
19 & 78 & 22 & 40 & irr & 73\\
23 & 52 & 44 & 56 & split & 10\\
29 & 13 & 53 & 16 & irr & 73\\
31 & 60 & 68 & 8 & split & 80\\
37 & 26 & 26 & 32 & split & 16\\
41 & 18 & 58 & 56 & irr & 73\\\bottomrule\end{tabular}\qquad
\begin{tabular}{@{}rrrrlr@{}}\toprule $\ell$ & $a(\ell,1)$ & $a(\ell,2)$ & $\varepsilon(\ell)$ & $P_\ell$ & ord\\\midrule
43 & 53 & 77 & 0 & split & 80\\
47 & 78 & 38 & 56 & split & 16\\
53 & 17 & 17 & 24 & split & 40\\
59 & 28 & 44 & 32 & split & 80\\
61 & 73 & 57 & 40 & split & 10\\
67 & -- & -- & 64 & rep & (3)\\
71 & 5 & 53 & 8 & split & 80\\
73 & 77 & 53 & 0 & split & 80\\
79 & -- & -- & 64 & rep & (3)\\
83 & 43 & 59 & 72 & irr & 73\\
89 & 32 & 8 & 40 & split & 20\\
97 & 3 & 3 & 56 & split & 10\\\bottomrule\end{tabular}
\caption{The second system of level $181$, $p=3$, $\F=\F_{81}$, $\ell_0=2$.}\label{tab:181b}\end{table}

\begin{table}[ht]\centering\small
\begin{tabular}{@{}rrrrlr@{}}\toprule $\ell$ & $a(\ell,1)$ & $a(\ell,2)$ & $\varepsilon(\ell)$ & $P_\ell$ & ord\\\midrule
2 & 18 & 50 & 48 & split & 16\\
5 & 29 & 53 & 32 & split & 40\\
7 & 44 & 60 & 64 & irr & 73\\
11 & 72 & 64 & 56 & rep & (6)\\
13 & 73 & 25 & 8 & irr & 73\\
17 & 44 & 28 & 32 & split & 10\\
19 & 53 & 69 & 72 & irr & 73\\
23 & 63 & 31 & 24 & split & 40\\
29 & 52 & 52 & 64 & irr & 73\\
31 & 38 & 6 & 64 & split & 8\\
37 & 7 & 23 & 40 & split & 80\\
41 & 62 & 54 & 56 & split & 5\\\bottomrule\end{tabular}\qquad
\begin{tabular}{@{}rrrrlr@{}}\toprule $\ell$ & $a(\ell,1)$ & $a(\ell,2)$ & $\varepsilon(\ell)$ & $P_\ell$ & ord\\\midrule
43 & 34 & 50 & 64 & irr & 73\\
47 & 63 & 47 & 40 & irr & 73\\
53 & 77 & 53 & 0 & rep & (15)\\
59 & 56 & 24 & 0 & split & 20\\
61 & 4 & 60 & 24 & irr & 73\\
67 & 39 & 23 & 72 & split & 40\\
71 & 47 & 79 & 56 & split & 40\\
73 & 61 & 29 & 40 & irr & 73\\
79 & 42 & 58 & 0 & split & 16\\
83 & 52 & 76 & 8 & split & 80\\
89 & 79 & 31 & 40 & split & 80\\
97 & 76 & 52 & 8 & split & 10\\\bottomrule\end{tabular}
\caption{The system of level $281$, $p=3$, $\F=\F_{81}$, $\ell_0=2$.}\label{tab:281}\end{table}

\begin{remark}\label[remark]{rem:others}
The second implementation lists all simple eigenvalues of $T(\ell_0,1)$ in $\Fq$. At level $223$ four of them give unitary systems, with $a(3,1)\in\{1,w,w^4,w^{16}\}$. Since $\varepsilon$ takes values in $\F_4$, the space $X_\varepsilon$ is defined over $\F_4$, and the systems with $a(3,1)=w^4,w^{16}$ are the conjugates of $\varphi_{223}$ under $\Gal(\F_{64}/\F_4)$. They give the same field. For the system with $a(3,1)=1$, as for the third unitary system at level $181$, with $a(2,1)=a(2,2)=w^{21}$, and the second one at level $281$, with $a(2,1)=a(2,2)=w^{74}$, every $P_\ell$ with $\ell<100$ has a root in $\Fq$. These systems are not used. As a consistency check, every order in the column ``ord'' of the four tables is an element order of $U_3(8)$, respectively $U_3(9)$.
\end{remark}

\begin{remark}\label[remark]{rem:torsion}
The four systems are torsion classes. Let $\mathcal O=W(\Fq)$ be the ring of Witt vectors, $\tilde\varepsilon$ the Teichm\"uller lift of $\varepsilon$, and $X_{\mathcal O}=(\St\otimes\mathcal O_{\tilde\varepsilon})_\Gamma$, a finitely generated $\mathcal O$-module with $X_{\mathcal O}\otimes\Fq=X_\varepsilon$. Let $\mathfrak m$ be the maximal ideal of the Hecke algebra attached to one of the four systems. Since the eigenvalue is simple, $(X_{\mathcal O})_{\mathfrak m}$ is cyclic, so it is isomorphic to $\mathcal O$ or to $\mathcal O/p^e$ for some $e\ge1$. It is isomorphic to $\mathcal O/p$ exactly when the eigenfunctional does not lift to a Hecke eigenfunctional with values in $W_2(\Fq)=\mathcal O/p^2$. The lifting problem is a linear system over $\Fq$. In it the relations of \cref{lem:presentation} are taken over $W_2(\Fq)$, where (R2) carries the sign of the permutation. For $p=2$ this sign is not visible in $\F_{64}$, and an orbit whose stabilizer acts by $-1$ contributes the relation $2e(b)=0$. For each of the four systems the linear system has no solution, and the eigenfunctional does not even lift to a functional on $X_{\mathcal O}\otimes W_2(\Fq)$. Hence $(X_{\mathcal O})_{\mathfrak m}\cong\mathcal O/p$, and the system is not the reduction of a system of Hecke eigenvalues of $X_{\mathcal O}\otimes\Q_p$, that is, of characteristic zero with the same level, character and weight. At levels $181$ and $281$ every other simple eigenvalue of $T(2,1)$ in $\F_{81}$ does lift to $W_2(\F_{81})$, and at level $223$ the simple eigenvalue $1$ of $T(3,1)$ lifts to $W_2(\F_{64})$. The dimensions of $X_\varepsilon$ in other characteristics are consistent with this. With $\varepsilon$ replaced by a character of order $m$ with values in $\F_\ell$, $\ell\equiv1$ modulo $m$, one finds at level $223$ the dimensions $39$ and $38$ for $\ell=7$ and $19$ and the dimension $37$ for $\ell=13,31,37,43$, and one finds the dimensions $29$ at level $181$ and $45$ at level $281$ for $\ell=11,31,41,61,71$. These numbers bound the rank of $X_{\mathcal O}$, while the dimensions in characteristic $p$ are $41$, $33$ and $46$. At level $281$ the excess is a single dimension, and $\varphi_{281}$ is the only simple eigenvalue of $T(2,1)$ in $\F_{81}$ that does not lift.
\end{remark}

The systems were found by a search, with the first implementation, over the prime levels $N\le401$ for $p=3$ with $\varepsilon$ of order $5$ or $10$, and for $p=2$ with $\varepsilon$ trivial or of order $3$. Only simple eigenvalues of $T(\ell_0,1)$ lying in $\Fq$ were examined, and the search found no unitary systems with an irreducible $P_\ell$ other than those of \cref{prop:data}. For $\varepsilon$ of order $3$ and $p=2$, where there are $37$ prime levels $N<400$, and for $\varepsilon$ even of order $10$ and $p=3$, where there are six, the search was repeated with the third implementation. It finds the same systems, and no other simple unitary system with Frobenius elements of orders $19$ and $7$, respectively $73$ and $80$, at the primes below $100$.

\section{The Galois extensions}

\begin{theorem}\label{thm:main}
\textup{(i)} There is a Galois extension of $\Q$ with group $U_3(8)$, unramified outside $\{2,223\}$.
\textup{(ii)} There are three distinct Galois extensions of $\Q$ with group $U_3(9)$, two of them unramified outside $\{3,181\}$ and one unramified outside $\{3,281\}$.
\end{theorem}

\begin{proof}
By \cref{prop:data,lem:simple} the systems $\varphi_{223}$, $\varphi_{181}$, $\varphi_{181}'$ and $\varphi_{281}$ are unitary with values in $\Fq$. Each of \cref{tab:223,tab:181a,tab:181b,tab:281} contains a prime $\ell$ with $P_\ell$ irreducible over $\Fq$ and a prime with three distinct roots in $\Fq$. By \cref{lem:image} the representation $\rho=\rho_\varphi$ of \cref{thm:attached} is absolutely irreducible and, after conjugation, takes values in $\GU_3(q)$. Let $H\subseteq\PGU_3(q)$ be its projective image. Let $L$ be the fixed field of the kernel of $\Gal(\overline\Q/\Q)\to H$. It is a Galois extension of $\Q$ with group $H$, unramified outside $pN$ by \cref{thm:attached}.

The Frobenius elements that determine $H$ are recorded in the following array. For each system, $P_\ell$ has no root in $\Fq$ and $X^o=w^h$ in $\Fq[X]/(P_\ell)$, and $P_{\ell'}$ has the three distinct roots $w^i,w^j,w^k$ in $\Fq$.
\[
\begin{array}{c|rrr|rcr}
\text{system} & \ell & o & h & \ell' & (i,j,k) & o'\\ \hline
\varphi_{223} & 3 & 19 & 35 & 19 & (8,35,62) & 7\\
\varphi_{181} & 2 & 73 & 32 & 23 & (8,19,69) & 80\\
\varphi_{181}' & 2 & 73 & 32 & 11 & (45,64,75) & 80\\
\varphi_{281} & 7 & 73 & 64 & 37 & (29,32,59) & 80
\end{array}
\]
These entries can be checked by hand from the tables, reducing powers of $X$ by $P_\ell(X)=0$. Since $o$ is a prime and the class of $X$ is not a scalar, $o$ is the order of the companion matrix of $P_\ell$ in $\PGL_3(\Fq)$. A diagonal matrix with entries $w^i,w^j,w^k$ has order $o'=(q^2-1)/\gcd(q^2-1,i-j,i-k)$ in $\PGL_3(\Fq)$. By \cref{lem:companion} the images of $\Frob_\ell$ and $\Frob_{\ell'}$ in $H$ have orders $o$ and $o'$.

Let $q=8$. By \cref{lem:image} we may assume that $\rho$ takes values in $\GU_3(8)$, and $\det\rho=\varepsilon$, since $\omega$ is trivial for $p=2$. As $\varepsilon$ has order $3$, $\det\rho(g)\in\mu_3$ for all $g$, and by \cref{lem:psu} the image of $\rho(g)$ in $\PGU_3(8)$ lies in $U_3(8)$. Thus $H\subseteq U_3(8)$. The group $H$ contains elements of orders $19$ and $7$, and $H=U_3(8)$ by \cref{cor:generation}.

Let $q=9$. By \cref{lem:psu}, $H\subseteq\PGU_3(9)=U_3(9)$. In each of the three cases $H$ contains elements of orders $73$ and $80$, and $H=U_3(9)$ by \cref{cor:generation}.

The image of $\Frob_5$ in $\Gal(L/\Q)\cong U_3(9)$ has order $16$ for $\varphi_{181}$ and order $73$ for $\varphi_{181}'$, and the image of $\Frob_2$ has order $16$ for $\varphi_{281}$ and $73$ for the other two systems. Since the order of the Frobenius class does not depend on the isomorphism of $\Gal(L/\Q)$ with $H$, the three fields are distinct.
\end{proof}

\begin{corollary}\label[corollary]{cor:product}
The groups $U_3(8)\times U_3(9)^k$ for $0\le k\le3$, and $U_3(9)^k$ for $1\le k\le 3$, are Galois groups over $\Q$.
\end{corollary}

\begin{proof}
Let $L_1,\dots,L_r$ be distinct Galois extensions of $\Q$ whose groups $G_1,\dots,G_r$ are nonabelian and simple. We show by induction on $r$ that their compositum has group $G_1\times\dots\times G_r$. Let $M$ be the compositum of $L_1,\dots,L_{r-1}$, with group $G_1\times\dots\times G_{r-1}$. The field $L_r\cap M$ is Galois over $\Q$, and its group is a quotient of the simple group $G_r$. If $L_r\cap M\ne\Q$, then $L_r\subseteq M$, and $G_r$ is a quotient of $G_1\times\dots\times G_{r-1}$. The images of the factors $G_i$ in this quotient are normal subgroups which commute with each other and generate it. As $G_r$ is simple and nonabelian, exactly one factor $G_i$ maps onto $G_r$, isomorphically, and the others map trivially. Then $L_r=L_i$, which is excluded. Hence $L_r\cap M=\Q$, and the compositum of $M$ and $L_r$ has group $G_1\times\dots\times G_r$. The corollary follows by applying this to the fields of \cref{thm:main}.
\end{proof}

\begin{remark}
The group $U_3(q)$ acts doubly transitively on the $q^3+1$ isotropic points of the projective plane over $\Fq$ with respect to the Hermitian form, with point stabilizer of index $q^3+1$. Each field of \cref{thm:main} is therefore the splitting field of an irreducible polynomial over $\Q$ of degree $513$ for $U_3(8)$ and $730$ for $U_3(9)$. We do not know how to compute these polynomials. The method of \cite{Mascot} requires the representation to occur in the \'etale cohomology of an explicit variety.
\end{remark}

{\raggedright

\par}

\end{document}